\documentclass[11pt,a4paper,reqno]{amsart}
\usepackage[a4paper,left=2.5cm,right=2.5cm,top=3cm,bottom=3cm]{geometry}
\usepackage[T1]{fontenc}
\usepackage{lmodern}
\usepackage{amsmath,amssymb,amsthm}
\usepackage{tikz-cd}
\usepackage[hidelinks,pdfauthor={Johann Langemets and Natalia Saealle},pdftitle={Small diameter properties and their pointwise versions in Banach spaces}]{hyperref}
\newtheorem{maintheorem}{Theorem}

\newtheorem{theorem}{Theorem}[section]
\newtheorem{lemma}[theorem]{Lemma}
\newtheorem{proposition}[theorem]{Proposition}
\newtheorem{corollary}[theorem]{Corollary}
\theoremstyle{definition}
\newtheorem{definition}[theorem]{Definition}
\newtheorem{example}[theorem]{Example}
\theoremstyle{remark}
\newtheorem{remark}[theorem]{Remark}
\numberwithin{equation}{section}
\newcommand{\real}{\mathbb R}
\newcommand{\natu}{\mathbb N}
\newcommand{\Ccal}{\mathcal C}
\newcommand{\pten}{\widehat{\otimes}_{\pi}}
\DeclareMathOperator{\diam}{diam}
\DeclareMathOperator{\conv}{conv}
\DeclareMathOperator{\sign}{sign}
\DeclareMathOperator{\semiDent}{semiDent}
\DeclareMathOperator{\semiPC}{semiPC}
\DeclareMathOperator{\semiSCS}{semiSCS}
\DeclareMathOperator{\SCS}{SCS}
\DeclareMathOperator{\PC}{PC}
\newcommand{\cconv}{\overline{\conv}}

\begin{document}
\title[Small diameter properties and semi denting points]{Small diameter properties and their pointwise versions\\ in Banach spaces}
\author[Langemets]{Johann Langemets}
\address[Langemets]{Institute of Mathematics and Statistics, University of Tartu, Narva mnt 18, 51009 Tartu, Estonia}
\email{johann.langemets@ut.ee}
\urladdr{https://www.johannlangemets.com/}
\urladdr{\href{https://orcid.org/0000-0001-9649-7282}{ORCID: \texttt{0000-0001-9649-7282}}}
\author[Saealle]{Natalia Saealle}
\address[Saealle]{Institute of Mathematics and Statistics, University of Tartu, Narva mnt 18, 51009 Tartu, Estonia}
\email{natalia.saealle@ut.ee}
\urladdr{\href{https://orcid.org/0009-0008-1511-228X}{ORCID: \texttt{0009-0008-1511-228X}}}
\thanks{This work was supported by the Estonian Research Council grant (PRG2545).}
\date{}

\begin{abstract}
We use a dentable subset of $c_0$ constructed by M.~Edelstein to show that there is an equivalent renorming of $c_0$, which has the ball
dentable property (BDP), has no semi denting or semi PC points in its
unit ball, and that the only semi SCS point of its unit ball is the origin. This answers two questions of S.~Basu
and S.~Seal. We characterize the BDP, the ball huskable property (BHP),
and the ball small combination of slices property (BSCSP) for
$L_p(\mu,X)$ when $1<p<\infty$ and $\mu$ is a finite nonzero measure.
For atomless $\mu$, $L_p(\mu,X)$ has the BHP exactly when $X$ has the BDP.
If $\mu$ has an atom, the criterion is the BHP of $X$. In both cases,
$L_p(\mu,X)$ has the BDP exactly when $X$ does, and it has the BSCSP
whenever scalar $L_p(\mu)$ is infinite-dimensional.
We also describe the three ball properties and the semi SCS points
of finite and countable direct sums. For projective tensor products
we settle both converses asked by S.~Basu, P.~P.~Behera, D.~Gothwal,
and S.~Seal. The semi denting points are precisely the elementary
tensors of semi denting points. 
\end{abstract}
\maketitle

\section{Introduction}\label{sec:introduction}

Slices of small diameter are a central theme in the geometry of Banach
spaces. The unit ball of a Banach space may contain slices of
arbitrarily small diameter even though these slices do not accumulate
at any fixed point: as the diameter decreases, the slices may move
through the ball. Theorem~\ref{thm:A} below shows that this can happen
in the strongest possible way. Pointwise notions describe where the
small slices are located. A point $x_0$ of the unit ball is a semi
denting point if every norm neighborhood of $x_0$ contains a slice of
the ball, and it is a denting point in the sense of M.~A.~Rieffel
\cite[Definition~4]{Rieffel1967} if, in addition, this slice can be
chosen to contain $x_0$. Replacing slices by nonempty relatively weakly
open subsets, or by convex combinations of slices, gives the same
distinction between small sets somewhere in the ball, small sets near
a fixed point, and small sets containing that point. The aim of this
paper is to study the three resulting ball properties together with
their pointwise counterparts.

Throughout, Banach spaces are real and nonzero, and $B(x,\varepsilon)$
denotes the open ball with center $x$ and radius $\varepsilon$. Notation, in
particular for slices and convex combinations of slices, is
fixed in Section~\ref{sec:preliminaries}. The three concepts considered below come from earlier research by S.~Basu (2020) \cite{Basu2020}, S.~Basu and S.~Seal (2022) \cite{BasuSeal2022}, and S.~Basu and T.~S.~S.~R.~K. Rao (2016) \cite{BasuRao2016}.

\begin{definition}[{\cite{Basu2020}, \cite{BasuSeal2022}, \cite{BasuRao2016}}]\label{def:ball-properties}
A Banach space $X$ has the
\begin{itemize}
\item \emph{ball dentable property} (BDP for short) if for every $\varepsilon>0$ there exists a slice $S$ of the unit
 ball $B_X$ with $\diam S<\varepsilon$;
\item \emph{ball huskable property} (BHP for short) if for every $\varepsilon>0$ there exists a
 nonempty relatively weakly open subset $W$ of the unit ball $B_X$
 with $\diam W<\varepsilon$;
\item \emph{ball small combination of slices property} (BSCSP for
 short) if for every $\varepsilon>0$ there exists
 a convex combination $C$ of slices of the unit ball $B_X$ with
 $\diam C<\varepsilon$.
\end{itemize}
\end{definition}

These are ball versions of classical properties. A Banach space has
the Radon--Nikod\'ym property (RNP) if and only if every nonempty
closed bounded convex subset $K$ has slices of arbitrarily small
diameter, that is, $K$ is dentable
\cite{Rieffel1967,DavisPhelps1974,Huff1974}. For the same class of
sets, the condition with nonempty relatively weakly open subsets of
$K$ gives the convex point of continuity property (CPCP)
\cite{Bourgain1980}, and the condition with convex combinations of
slices of $K$ gives strong regularity \cite{GGMS1987}. The point of
continuity property (PCP) tests every nonempty closed bounded set,
convex or not. Equivalently, each such set has a point of
weak-to-norm continuity \cite{EdgarWheeler1984}. The BDP, the BHP, and the BSCSP
test the three small-diameter conditions on the single set $B_X$, so
the RNP implies the BDP, the CPCP implies the BHP, and strong regularity implies
the BSCSP. For more on these classical properties see
\cite{Bourgin1983,GGMS1987,Rosenthal1988}. Semi denting points were introduced by
D.~Chen and B.-L.~Lin in 1995 \cite{ChenLin1995}, and semi PC and
semi SCS points by S.~Basu and S.~Seal in 2026 \cite{BasuSeal2026}.

\begin{definition}[{\cite{ChenLin1995}, \cite{BasuSeal2026}}]\label{def:semi-points}
Let $X$ be a Banach space and let $B\subset X$ be a nonempty bounded
set. A point $x_0\in B$ is
\begin{itemize}
\item a \emph{semi denting point} of $B$ if, for every
 $\varepsilon>0$, there is a slice $S$ of $B$ such that
 $S\subset B(x_0,\varepsilon)$;
\item a \emph{semi point of continuity} (\emph{semi PC point}) of $B$
 if, for every $\varepsilon>0$, there is a nonempty relatively weakly
 open subset $W$ of $B$ such that $W\subset B(x_0,\varepsilon)$;
\item a \emph{semi small combination of slices point}
 (\emph{semi SCS point}) of $B$ if, for every $\varepsilon>0$, there
 is a convex combination of slices $C$ of $B$ such that
 $C\subset B(x_0,\varepsilon)$.
\end{itemize}
Requiring also that $x_0$ belong to $S$, $W$, or $C$, respectively,
gives the usual denting points, points of continuity (PC points), and
SCS points. We write $\semiDent(B)$, $\semiPC(B)$, and $\semiSCS(B)$
for the three sets of semi points, and use $\PC(B)$ and $\SCS(B)$ for
the usual PC and SCS points. Analogously, one can define their
weak$^*$-counterparts in dual spaces by considering weak$^*$-slices,
nonempty relatively weak$^*$-open sets, and convex combinations of
weak$^*$-slices, respectively.
\end{definition}

Thus semi denting, semi PC, and semi SCS points of $B_X$ are the
pointwise counterparts of the BDP, the BHP, and the BSCSP, respectively. If
$B_X$ has a semi point of one of these kinds, then $X$ has the
corresponding ball property. In the terminology of V.~Kadets,
M.~Mart\'in, J.~Mer\'i, and A.~Quero, a semi denting point of $B_X$
is a \emph{point of sliced fragmentability}
\cite[Definition~4]{KadetsMartinMeriQuero2024}.
For the other pointwise notions see also \cite{BasuBeheraGothwalSeal2026}.
A slice is relatively weakly open, and Bourgain's lemma gives a
convex combination of slices inside each nonempty relatively weakly
open subset of $B_X$ \cite[Lemma~II.1]{GGMS1987},
\cite[Lemma~2.2]{MartinPerreauRuedaZoca2024}.
Together with the previous observation, this gives the diagram in
Figure~\ref{fig:properties}. There a vertical arrow labelled
$\ne\varnothing$ means that if the set above it is nonempty, then $X$
has the property below it. The rightmost one is an equivalence by
Lemma~\ref{lem:semiscs-basic}.

\begin{figure}[ht]
\[
\begin{tikzcd}[column sep=normal, row sep=large]
 \semiDent(B_X) \arrow[r, phantom, "\subseteq" description]
   \arrow[d, Rightarrow, "\ne\varnothing"']
 & \semiPC(B_X) \arrow[r, phantom, "\subseteq" description]
   \arrow[d, Rightarrow, "\ne\varnothing"']
 & \semiSCS(B_X) \arrow[d, Leftrightarrow, "\ne\varnothing"'] \\
 \mathrm{BDP} \arrow[r, Rightarrow, shorten=1.5em]
 & \mathrm{BHP} \arrow[r, Rightarrow, shorten=1.5em]
 & \mathrm{BSCSP}
\end{tikzcd}
\]
\caption{Small diameter properties and semi points}\label{fig:properties}
\end{figure}

\begin{remark}\label{rem:sphere}
Every slice of $B_X$ meets $S_X$. Hence every semi denting
point of $B_X$ belongs to $S_X$.
If $X$ is infinite-dimensional, every nonempty relatively weakly
open subset of $B_X$ meets $S_X$. Indeed, one can move from a point
of a basic weak neighborhood along the common kernel of its finitely
many defining functionals until reaching the sphere.
Consequently, $\semiPC(B_X)\subset S_X$.
If $X$ is finite-dimensional, then $\PC(B_X)=\semiPC(B_X)=B_X$.
\end{remark}

Our three main results are the following. The first measures the gap
between a ball property and its pointwise versions. M.~Edelstein
\cite[Proposition~1]{Edelstein1973} constructed a dentable, closed,
bounded, symmetric convex body in $c_0$ without extreme points. It is
the unit ball of an equivalent norm on $c_0$ with the BDP, and it has no
denting points, since denting points are extreme. The semi denting
case requires a further argument. Indeed, J.~P.~Moreno and R.~Schneider
\cite[remark following Corollary~3.3]{MorenoSchneider2007} observed
that in finite dimensions the semi denting points of the unit ball
form the norm closure of its extreme points. A.~S.~Granero, J.~P.~Moreno, and
R.~R.~Phelps \cite[p.~413]{GraneroMorenoPhelps2004} give a three-dimensional
example in which exposed points converge to the midpoint of a
nontrivial segment in the unit sphere. As noted there, this midpoint
is semi denting but not denting. In the canonical realization of this finite-dimensional
space as the dual of its dual, the same slices are weak$^*$-slices.
S.~Basu and S.~Seal showed that every semi weak$^*$-denting point of
$B_{X^*}$ is a norm limit of extreme points of $B_{X^*}$, and asked
whether every semi weak$^*$-denting point of $B_{X^*}$ must itself be
an extreme point \cite[Question~4.5]{BasuSeal2026}. This example
answers their question in the negative.
S.~Basu and S.~Seal noted that $X$ has the BDP (respectively, the BHP)
if $B_X$ has a semi denting (respectively, semi PC) point. By a result
of M.~Mart\'in, Y.~Perreau, and A.~Rueda Zoca, $X$ has the BSCSP if
and only if $0$ is an SCS point of $B_X$
\cite[Corollary~5.7]{MartinPerreauRuedaZoca2024}. S.~Basu and S.~Seal asked
whether the BDP (respectively, the BHP) of $X$ forces $B_X$ to have a
semi denting (respectively, semi PC) point, and whether the BSCSP
forces $B_X$ to have a nonzero semi SCS point
\cite[Questions~4.2 and~4.3]{BasuSeal2026}. Theorem~\ref{thm:A}
determines the semi points of Edelstein's ball and answers all of
these questions in the negative with a single space.

\begin{maintheorem}\label{thm:A}
The space $c_0$ with Edelstein's equivalent norm has the BDP. Its unit
ball has no semi denting points and no semi PC points, and its only
semi SCS point is the origin.
\end{maintheorem}

The last conclusion cannot be improved. Unlike
\cite[Definition~1(iii)]{BasuRao2016}, we do not exclude the origin
from being an SCS point. If $C$ is a convex combination of slices of
$B_X$, then so is $\tfrac12(C-C)$, which contains $0$ and has diameter
at most $\diam C$. Hence the BSCSP already forces $0\in\SCS(B_X)$
(Lemma~\ref{lem:semiscs-basic}).

The second describes the three ball properties of Lebesgue--Bochner
spaces completely. For the classical properties, Z.~Hu and B.-L.~Lin
showed that, for $1<p<\infty$, the RNP and the CPCP coincide in
$L_p(\mu,X)$ whenever $\mu$ is not purely atomic \cite[Corollary~2.5]{HuLin1993}.
Theorem~\ref{thm:B}(2) gives the ball analogue only for atomless
measures: then $L_p(\mu,X)$ has the BHP exactly when $X$ has the BDP. If
$\mu$ has even one atom, the criterion is the BHP of $X$ instead.
For finite measures and $1\le p<\infty$, S.~Basu and S.~Seal proved
that the BDP and the BHP pass from $L_p(\mu,X)$ to $X$, and asked
whether the converse implications hold \cite[Remark~3.3]{BasuSeal2022}.
Theorem~\ref{thm:B} settles both for $1<p<\infty$: the BDP passes from
$X$ to $L_p(\mu,X)$, and the BHP does so when $\mu$ has an atom, but not
in general for Lebesgue measure on $[0,1]$
(Example~\ref{ex:bochner-bhp}).
They later extended these results to K\"othe--Bochner spaces $E(X)$
and asked whether the BSCSP of $E(X)$ implies the BSCSP of $X$
\cite[question after Corollary~2.7]{BasuSeal2024}.
Theorem~\ref{thm:B}(3) answers this in the negative: $L_p(\mu,X)$ has
the BSCSP for every $X$ whenever scalar $L_p(\mu)$ is
infinite-dimensional. For instance, $\ell_p(c_0)$ has the BSCSP
although $c_0$ does not. This counterexample already follows from
A.~Rueda Zoca's countable-sum theorem
\cite[Proposition~7.1]{RuedaZoca2026}.

\begin{maintheorem}\label{thm:B}
Let $1<p<\infty$, let $\mu$ be a finite nonzero measure, and let $X$
be a Banach space.
\begin{enumerate}
\item $L_p(\mu,X)$ has the BDP if and only if $X$ has the BDP.
\item If $\mu$ has an atom, then $L_p(\mu,X)$ has the BHP if and only if
 $X$ has the BHP. If $\mu$ is atomless, then $L_p(\mu,X)$ has the BHP if and
 only if $X$ has the BDP.
\item $L_p(\mu,X)$ has the BSCSP if and only if $X$ has the BSCSP or scalar
 $L_p(\mu)$ is infinite-dimensional.
\end{enumerate}
\end{maintheorem}

The third result concerns the projective tensor product. At the ball
level, $X\pten Y$ has the BDP if and only if $X$ and $Y$ both have the BDP
\cite[Corollary~2.8]{BasuBecerraSealVillegas2023}. At the pointwise level,
D.~Werner \cite[Corollary~4]{Werner1987} characterized its denting
points as the elementary tensors of denting points.
Theorem~\ref{thm:C} gives the corresponding characterization for
semi denting points.
S.~Basu, P.~P.~Behera, D.~Gothwal, and S.~Seal proved that $a\otimes b$
is a semi SCS point of $B_{X\pten Y}$ whenever $a$ is a semi denting
point of $B_X$ and $b$ is a semi SCS point of $B_Y$
\cite[Theorem~5.1]{BasuBeheraGothwalSeal2026}. They also showed that
elementary tensors of semi denting points are semi denting
\cite[Corollary~5.2]{BasuBeheraGothwalSeal2026}, and asked whether the
converses hold \cite[Question~5.3]{BasuBeheraGothwalSeal2026}.
Theorem~\ref{thm:C} proves the converse of the corollary: if
$a\in S_X$, $b\in S_Y$, and $a\otimes b$ is semi denting, then so are
$a$ and $b$. It also shows that every semi denting point
of $B_{X\pten Y}$ is an elementary tensor.
Example~\ref{ex:mixed-converse} disproves the converse of the theorem
by exhibiting an SCS elementary tensor in $\ell_1^2\pten\ell_1^2$
whose two unit factors both fail to be semi denting.

For subsets $A\subset X$ and $D\subset Y$ we write
$A\otimes D=\{a\otimes b:a\in A,\ b\in D\}$.

\begin{maintheorem}\label{thm:C}
Let $X$ and $Y$ be Banach spaces. Then
\[
 \semiDent(B_{X\pten Y})=\semiDent(B_X)\otimes\semiDent(B_Y).
\]
\end{maintheorem}

Section~\ref{sec:preliminaries} identifies $\semiSCS(B_X)$ with the
norm closure of $\SCS(B_X)$. S.~Basu and S.~Seal showed that if the
weak$^*$-SCS points of $B_{X^*}$ are norm dense in $B_{X^*}$, then every
point of $B_{X^*}$ is a semi weak$^*$-SCS point, and asked whether the
converse holds \cite[Question~4.24]{BasuSeal2026}. The weak$^*$
analogue of our identification,
Corollary~\ref{cor:weak-star-scs-density}, answers this in the
affirmative.
Section~\ref{sec:separation} proves Theorem~\ref{thm:A}.
Section~\ref{sec:sums} treats ball properties of direct sums and
Section~\ref{sec:bochner} uses them in the proof of Theorem~\ref{thm:B}.
Section~\ref{sec:semi-sums} describes semi points of direct sums.
S.~Basu, P.~P.~Behera, D.~Gothwal, and S.~Seal proved that if $(x,y)$
is a semi SCS point of $B_{X\oplus_\infty Y}$, then $x$ and $y$ are
semi SCS points of $B_X$ and $B_Y$, respectively, and asked whether the
converse holds \cite[Question~3.20]{BasuBeheraGothwalSeal2026}.
Theorem~\ref{thm:sup-sums} answers this in the affirmative.
Section~\ref{sec:tensors} proves
Theorem~\ref{thm:C} and gives the tensor-product examples.

\section{Notation and preliminaries}\label{sec:preliminaries}

We denote the closed unit ball, the unit sphere, and the dual of a
Banach space $X$ by $B_X$, $S_X$, and $X^*$, respectively. We write $B(x,\varepsilon)$ for the open
ball with center $x$ and radius $\varepsilon$. 
For a nonempty bounded set \(B\subset X\), \(0\ne f\in X^*\) and \(\alpha>0\), the set
\[
S(B,f,\alpha)=\{x\in B:f(x)>\sup f(B)-\alpha\}
\]
is called a \emph{slice} of \(B\).
 For $B=B_X$ we have
$\sup f(B_X)=\|f\|$, and by rescaling $\alpha$ we may always take
$f$ of norm one. A convex combination of slices of $B$ is a set
$\sum_{i=1}^m\lambda_i S_i$, where the $S_i$ are slices of $B$,
$\lambda_i>0$, and $\sum_i\lambda_i=1$. We denote the collection
of convex combinations of slices of $B_X$ by $\Ccal(X)$. In a dual
space, weak$^*$-slices are defined in the same way, with $f$ taken
from the predual.

We next record some elementary facts about semi points of $B_X$.
It follows directly from Definition~\ref{def:semi-points} that
the sets $\semiDent(B_X)$, $\semiPC(B_X)$, and $\semiSCS(B_X)$
are norm closed and symmetric.
\begin{lemma}\label{lem:semiscs-basic}
The set $\semiSCS(B_X)$ is convex.
Moreover,
\[
 X\text{ has the BSCSP}
 \quad\Longleftrightarrow\quad 0\in\SCS(B_X)
 \quad\Longleftrightarrow\quad \semiSCS(B_X)\ne\varnothing .
\]
\end{lemma}
\begin{proof}
If $C\subset B(x,\varepsilon)$ and $D\subset B(y,\varepsilon)$
belong to $\Ccal(X)$, then $tC+(1-t)D$ lies in
$B(tx+(1-t)y,\varepsilon)$ for $0\le t\le1$ and belongs to
$\Ccal(X)$.

For the moreover part, the first equivalence is due to M.~Mart\'in,
Y.~Perreau, and A.~Rueda Zoca
\cite[Corollary~5.7]{MartinPerreauRuedaZoca2024}; for completeness we
include the short argument. By definition, any semi SCS point gives the BSCSP. Conversely, for $C\in\Ccal(X)$
of diameter less than $2\varepsilon$, the convex combination of
slices $\tfrac12(C-C)$ contains zero and lies in $B(0,\varepsilon)$.
\end{proof}

\begin{proposition}\label{prop:scs-semiscs-closure}
For every Banach space $X$, we have
\[
 \semiSCS(B_X)=\overline{\SCS(B_X)}^{\|\cdot\|}.
\]
On the interior of $B_X$ the two sets coincide.
\end{proposition}
\begin{proof}
Fix $x\in\semiSCS(B_X)$ with $\|x\|<1$ and $\varepsilon>0$.
Choose $0<t<1$ such that $2t<\varepsilon$ and take
$C\in\Ccal(X)$ with
$
 C\subset B\bigl(x,t(1-\|x\|)\bigr).
$
Since $B_X$ is itself a slice, we have
$
 (1-t)C+tB_X\in\Ccal(X).
$
For every $c\in C$,
\[
 \|x-(1-t)c\|
 \le t\|x\|+(1-t)\|x-c\|
 <t\|x\|+t(1-\|x\|)=t.
\]
Consequently,
$
 x\in (1-t)C+tB_X\subset B(x,2t)\subset B(x,\varepsilon).
$
Hence $x$ is an SCS point. 

For an arbitrary
$x\in\semiSCS(B_X)$, convexity and symmetry give
$sx\in\semiSCS(B_X)$ for $0<s<1$, and these interior points converge
to $x$ as $s\to1$. The reverse inclusion follows from norm
closedness of $\semiSCS(B_X)$.
\end{proof}

\begin{corollary}\label{cor:weak-star-scs-density}
For every Banach space $X$, the semi weak$^*$-SCS points of $B_{X^*}$
form the norm closure of its weak$^*$-SCS points. In particular,
every point of $B_{X^*}$ is semi weak$^*$-SCS if and only if the
weak$^*$-SCS points are norm dense in $B_{X^*}$.
\end{corollary}
\begin{proof}
The proof of Proposition~\ref{prop:scs-semiscs-closure} applies to
$B_{X^*}$ with slices defined by elements of $X$. In particular,
$B_{X^*}$ itself is a weak$^*$-slice, so the same convex combinations
give the assertion on the interior and the same radial approximation
gives the closure identity.
\end{proof}

\section{A space with the BDP and no nonzero semi points}\label{sec:separation}

We use the convex body constructed by M.~Edelstein
\cite[Proposition~1]{Edelstein1973}. Let $(e_n)$ be the unit vector
basis of $c_0$ and, for $n\in\natu$, put $r_n=2^{1-n}$ and
\[
 D_n^\pm=\pm(2-r_n)e_n+r_nB_{c_0},\qquad
 K=\cconv\bigcup_{n=1}^\infty(D_n^+\cup D_n^-),
\]
where $B_{c_0}$ is the closed unit ball for the supremum norm.
Since $\tfrac12(D_1^++D_1^-)=B_{c_0}$, we have
$B_{c_0}\subset K\subset 2B_{c_0}$. Thus $K$ is the unit ball
of an equivalent norm on $c_0$. We denote the resulting space by $X$
and write $\diam_\infty$ for diameter in the supremum norm.

Edelstein's dentability result gives part~(1) of
Theorem~\ref{thm:bdp-without-semi-points}. For parts~(2) and~(3),
we use the following estimate to show that every coordinate of a
semi SCS point of $K$ must vanish.

\begin{lemma}\label{lem:edelstein-coordinate}
For every $C\in\Ccal(X)$ there is a point $u\in C$ such that
\[
 r_j|u(j)|\le\diam_\infty C\qquad(j\in\natu).
\]
\end{lemma}
\begin{proof}
Write $C=\sum_{i=1}^m\lambda_i S_i$.
Since $K$ is the closed convex hull of the balls $D_n^\pm$,
each $S_i$ meets one of them. By truncation, we may choose
a finitely supported $u_i\in S_i\cap(D_{n_i}^+\cup D_{n_i}^-)$
for some $n_i\in\natu$.
Put $u=\sum_{i=1}^m\lambda_i u_i\in C$ and
$R=\sum_{i=1}^m\lambda_i r_{n_i}$.
For sufficiently large $k$, both $u_i\pm r_{n_i}e_k$
belong to the same ball as $u_i$ and, by weak convergence
to $u_i$, also to $S_i$ for every $i$.
Thus $u\pm Re_k\in C$, so $2R\le\diam_\infty C$.
Since $|u_i(n_i)|\le2$ and $|u_i(j)|\le r_{n_i}$
for $j\ne n_i$, we have $r_j|u_i(j)|\le2r_{n_i}$
for all $i$ and $j$. Hence
\[
r_j|u(j)|\le\sum_{i=1}^m\lambda_i r_j|u_i(j)|
 \le2R\le\diam_\infty C.
\qedhere
\]
\end{proof}

\begin{theorem}[Theorem~\ref{thm:A}]\label{thm:bdp-without-semi-points}
Let $X$ be $c_0$ with unit ball $K$ as above. Then $X$ and its dual
are separable, and the following hold.
\begin{enumerate}
\item $X$ has the BDP, hence also the BHP and the BSCSP.
\item $\semiSCS(B_X)=\SCS(B_X)=\{0\}$.
\item $\semiDent(B_X)=\semiPC(B_X)=\varnothing$.
\end{enumerate}
\end{theorem}

\begin{proof}
Since $X$ is a renorming of $c_0$, it is separable and its dual is
isomorphic to $\ell_1$, hence also separable.

(1) By \cite[Proposition~1]{Edelstein1973}, $K$ is dentable in the
supremum norm. The two norms are equivalent, so $K=B_X$ also has
slices of arbitrarily small diameter in the norm of $X$.

(2) Let $x\in\semiSCS(B_X)$ and fix $j\in\natu$. Given
$\varepsilon>0$, equivalence of the norms gives $C\in\Ccal(X)$ with
$\|v-x\|_\infty<\varepsilon$ for all $v\in C$. In particular,
$\diam_\infty C\le2\varepsilon$. Take $u\in C$ as in
Lemma~\ref{lem:edelstein-coordinate}. Then
\[
 |x(j)|\le\|x-u\|_\infty+|u(j)|
 <\varepsilon+\frac{2\varepsilon}{r_j}.
\]
Letting $\varepsilon\to 0$ gives $x(j)=0$. This holds for
every $j$, so $x=0$. Conversely, (1) and
Lemma~\ref{lem:semiscs-basic} give $0\in\SCS(B_X)\subset\semiSCS(B_X)$.

(3) Since $X$ is infinite-dimensional, every semi PC point of $B_X$
has norm one by Remark~\ref{rem:sphere}. Hence
$\semiDent(B_X)\subset\semiPC(B_X)\subset S_X\cap\semiSCS(B_X)
=\varnothing$ by (2).
\end{proof}

\section{Small diameter properties in direct sums}\label{sec:sums}

For direct sums we use the notation
\[
Z_{p,J}=\Bigl(\bigoplus_{j\in J}X_j\Bigr)_p
 \quad(1\le p\le\infty),\qquad
Z_{0,J}=\Bigl(\bigoplus_{j\in J}X_j\Bigr)_{c_0},
\]
where $J$ is nonempty and finite or countably infinite.
 We use $P_j$
and $\iota_j$ for the coordinate projection and embedding.

Write $Z=Z_{p,J}$. We first relate slices of $B_Z$ to slices in its
coordinate balls. S.~Basu and S.~Seal \cite[Lemma~2.3]{BasuSeal2022} proved the
following lemma for two summands. The general case follows by
grouping all summands except $X_j$ into a single space.

\begin{lemma}\label{lem:coordinate-concentration}
Let $1\le p<\infty$ and $j\in J$.
For every slice $S$ of $B_{X_j}$ and every $\varepsilon>0$,
there exists a slice $R$ of $B_Z$ such that
every $z=(z_i)_{i\in J}\in R$ satisfies
\[
 z_j\in S
 \qquad\text{and}\qquad
 \Bigl(\sum_{i\ne j}\|z_i\|^p\Bigr)^{1/p}<\varepsilon.
\]
\end{lemma}

\begin{lemma}\label{lem:coordinate-product}
Let $1\le p<\infty$ and let $A$ be a slice or a nonempty
relatively weakly open subset of $B_Z$.
For every $x=(x_j)_{j\in J}\in A$, there exist sets
$T_j\subset B_{X_j}$ of the same kind as $A$ such that
\[
 x\in\prod_{j\in J}\bigl(\|x_j\|T_j\bigr)\subset A.
\]
\end{lemma}

\begin{proof}
Fix $x\in A$ and choose $y_j\in B_{X_j}$ such that
$x_j=\|x_j\|y_j$ for each $j\in J$.

First suppose that $A=S(B_Z,f,\alpha)$ with $\|f\|=1$.
Since $J$ is at most countable, we may choose
$\varepsilon_j>0$ with
$\sum_{j\in J}\varepsilon_j<f(x)-(1-\alpha)$.
For each $j\in J$, put $f_j=f\circ\iota_j$ and
\[
 T_j=\{u\in B_{X_j}:\|x_j\|f_j(u)>f_j(x_j)-\varepsilon_j\}.
\]
Each $T_j$ is a slice of $B_{X_j}$ containing $y_j$. Indeed, if
$x_j=0$ or $f_j=0$, then $T_j=B_{X_j}$, which is itself a slice of
$B_{X_j}$, namely $S(B_{X_j},h,3)$ for any $h\in S_{X_j^*}$.
For arbitrary $u_j\in T_j$, the vector
$z=(\|x_j\|u_j)_{j\in J}$ belongs to $B_Z$ and,
since $p<\infty$,
\[
 f(z)=\sum_{j\in J}\|x_j\|f_j(u_j)
 \ge f(x)-\sum_{j\in J}\varepsilon_j>1-\alpha.
\]
Thus $z\in A$.

If $A$ is relatively weakly open, choose a finite intersection
of slices containing $x$ and contained in $A$. Apply the first
part to each slice and intersect the resulting coordinate slices.
For each $j\in J$, the resulting intersection is relatively
weakly open in $B_{X_j}$ and contains $y_j$.
\end{proof}

For $\ell_\infty$-sums, we use the product structure of the unit ball.
For related results, compare
\cite[proof of Theorem~2.29(c)]{Langemets2015} for slices and see
\cite[Lemma~4.5]{AbrahamsenLimaNygaard2013} for relatively weakly
open sets.

\begin{lemma}\label{lem:infty-products}
Let $Z=X\oplus_\infty Y$.
Every slice of $B_Z$ contains a product $S\times T$, where
$S$ and $T$ are slices of $B_X$ and $B_Y$, respectively.
Conversely, every such product contains a slice of $B_Z$.

Both assertions remain valid if slices are replaced by nonempty
relatively weakly open sets or by convex combinations of slices.
\end{lemma}
\begin{proof}
The assertions for relatively weakly open sets follow from
the product topology.

For slices, let $0\ne f\in X^*$, $0\ne g\in Y^*$ and
$\alpha,\beta>0$. Since $\|(f,g)\|=\|f\|+\|g\|$, we have
\[
 S(B_Z,(f,g),\min\{\alpha,\beta\})
 \subset S(B_X,f,\alpha)\times S(B_Y,g,\beta)
 \subset S(B_Z,(f,g),\alpha+\beta).
\]
The case $f=0$ or $g=0$ is immediate.

Now let $C=\sum_{i=1}^m\lambda_i R_i$ be a convex combination
of slices of $B_Z$. For each $i=1,\ldots,m$, choose slices
$S_i$ of $B_X$ and $T_i$ of $B_Y$ such that
$S_i\times T_i\subset R_i$. Then
\[
 \Bigl(\sum_{i=1}^m\lambda_i S_i\Bigr)\times
 \Bigl(\sum_{i=1}^m\lambda_i T_i\Bigr)
=\sum_{i=1}^m\lambda_i(S_i\times T_i)\subset C.
\]
Conversely, let $A=\sum_{i=1}^m\lambda_i S_i$ and
$D=\sum_{k=1}^n\omega_k T_k$ be convex combinations of slices
of $B_X$ and $B_Y$, respectively.
For each $i=1,\ldots,m$ and $k=1,\ldots,n$, choose a slice
$R_{ik}$ of $B_Z$ with $R_{ik}\subset S_i\times T_k$. Then
\[
 \sum_{i=1}^m\sum_{k=1}^n\lambda_i\omega_k R_{ik}
 \subset\sum_{i=1}^m\sum_{k=1}^n
 \lambda_i\omega_k(S_i\times T_k)
 =A\times D,
\]
where the equality follows from the convexity of the slices
$S_i$ and $T_k$.
\end{proof}

For infinite families, the supremum norm destroys all three
properties, as the following well-known lemma shows.

\begin{lemma}[{\cite[Example~3.1]{AbrahamsenLangemetsLima2016}, \cite[Proposition~3.4]{HallerLangemetsLimaNadel2019}}]\label{lem:infinite-sup-sums}
Let $J$ be infinite and let $Z$ be $Z_{\infty,J}$ or $Z_{0,J}$. Then
every convex combination of slices of $B_Z$ has diameter two.
\end{lemma}

Table~\ref{tab:sum-properties} collects the criteria for ball
properties. The results of S.~Basu and S.~Seal for two summands give the
finite-family criteria for the BDP and the BHP by induction
\cite[Propositions~2.4, 2.7, 2.8, and~2.11]{BasuSeal2022}.
For the BSCSP they treat $\ell_1$-sums (see also
\cite[Remark~12]{BasuRao2016}) and prove the implications from
a summand to the sum for $p<\infty$ and from the sum to its summands
for $p=\infty$ \cite[Propositions~2.12, 2.14, and~2.15]{BasuSeal2022}. For countably infinite
families and $1<p<\infty$, A.~Rueda Zoca proved that the sum always has
the BSCSP \cite[Proposition~7.1]{RuedaZoca2026}. The remaining finite-family
implications for the BSCSP are proved in Proposition~\ref{prop:finite-bscsp}.

\begin{table}[ht]
\caption{Ball properties of direct sums}\label{tab:sum-properties}
\centering
\begin{tabular}{@{}llll@{}}
\hline
Sum & BDP & BHP & BSCSP\\
\hline
\multicolumn{4}{@{}l}{\emph{$J$ finite}}\\[2pt]
$Z_{1,J}$ & some summand & some summand & some summand\\
 & \quad \cite{BasuSeal2022} & \quad \cite{BasuSeal2022} & \quad \cite{BasuSeal2022}\\[2pt]
$Z_{p,J}$, $1<p<\infty$ & some summand & some summand & some summand\\
 & \quad \cite{BasuSeal2022} & \quad \cite{BasuSeal2022} & \quad $\Leftarrow$ \cite{BasuSeal2022}, $\Rightarrow$ Prop.~\ref{prop:finite-bscsp}\\[2pt]
$Z_{\infty,J}=Z_{0,J}$ & every summand & every summand & every summand\\
 & \quad \cite{BasuSeal2022} & \quad \cite{BasuSeal2022} & \quad $\Rightarrow$ \cite{BasuSeal2022}, $\Leftarrow$ Prop.~\ref{prop:finite-bscsp}\\[2pt]
\hline
\multicolumn{4}{@{}l}{\emph{$J$ countably infinite}}\\[2pt]
$Z_{1,J}$ & small sets & small sets & small sets\\
 & \quad Thm.~\ref{thm:sum-properties} & \quad Thm.~\ref{thm:sum-properties} & \quad Thm.~\ref{thm:sum-properties}\\[2pt]
$Z_{p,J}$, $1<p<\infty$ & small sets & small sets & always\\
 & \quad Thm.~\ref{thm:sum-properties} & \quad Thm.~\ref{thm:sum-properties} & \quad \cite{RuedaZoca2026}\\[2pt]
$Z_{\infty,J}$, $Z_{0,J}$ & never & never & never\\
 & \quad Lem.~\ref{lem:infinite-sup-sums} & \quad Lem.~\ref{lem:infinite-sup-sums} & \quad Lem.~\ref{lem:infinite-sup-sums}\\
\hline
\end{tabular}
\end{table}
In Table~\ref{tab:sum-properties}, \emph{some summand} (\emph{every summand}) means that the sum has
the property if and only if some (every) summand has it. \emph{Small
sets} means that for every $\varepsilon>0$ some $B_{X_j}$ contains a
set of diameter less than $\varepsilon$ of the kind defining the
property: a slice, a nonempty relatively weakly open set, or a convex
combination of slices. \emph{Always} and \emph{never} mean that the
property holds, respectively fails, for every choice of nonzero
summands. The arrow $\Rightarrow$ denotes passage from the sum to
the indicated condition on the summands.

\begin{proposition}\label{prop:finite-bscsp}
Let $J$ be finite.
\begin{enumerate}
\item If $1<p<\infty$ and $Z_{p,J}$ has the BSCSP, then some $X_j$ has
 the BSCSP.
\item If every $X_j$ has the BSCSP, then $Z_{\infty,J}$ has the BSCSP.
\end{enumerate}
\end{proposition}

\begin{proof}
(1) By Deville's duality theorem \cite[Theorem~2]{Deville1988},
a Banach space fails the BSCSP if and only if its dual norm is
$\delta$-average rough for some $\delta>0$ (see \cite{Deville1988} or
\cite{HallerLangemetsNadel2018} for the definition). Suppose $X$ and $Y$
both fail the BSCSP, and choose a common such $\delta$ for $X^*$ and
$Y^*$. Put $q=p/(p-1)$. By R.~Haller, J.~Langemets, and R.~Nadel
\cite[Corollary~2.5(b)]{HallerLangemetsNadel2018}, the dual
$(X\oplus_p Y)^*=X^*\oplus_q Y^*$ is $2^{-1/q}\delta$-average
rough. Hence $X\oplus_p Y$ fails the BSCSP by Deville's theorem.
Induction on the number of summands gives the contrapositive of~(1).

(2) For $j_0\in J$ the space $Z_{\infty,J}$ is isometric to
$X_{j_0}\oplus_\infty\bigl(\bigoplus_{j\ne j_0}X_j\bigr)_\infty$. By
induction on $|J|$ it is therefore enough to treat
$Z=X\oplus_\infty Y$, where $X$ and $Y$ have the BSCSP. Given
$\varepsilon>0$, choose convex combinations of slices $A$ of $B_X$
and $D$ of $B_Y$ with diameters less than $\varepsilon$. By
Lemma~\ref{lem:infty-products}, $A\times D$ contains a convex
combination of slices $C$ of $B_Z$. In the supremum norm,
$\diam(A\times D)=\max\{\diam A,\diam D\}<\varepsilon$, so
$\diam C<\varepsilon$. Hence $Z$ has the BSCSP.
\end{proof}

For countably infinite families the picture is different.

\begin{theorem}\label{thm:sum-properties}
Let $J$ be countably infinite.
\begin{enumerate}
\item If $1\le p<\infty$, then $Z_{p,J}$ has the BDP if and only if for
 every $\varepsilon>0$ some $B_{X_j}$ contains a slice of diameter less
 than $\varepsilon$. The same equivalence holds for the BHP with a nonempty
 relatively weakly open set in place of a slice.
\item $Z_{1,J}$ has the BSCSP if and only if for every $\varepsilon>0$
 some $B_{X_j}$ admits a convex combination of slices of diameter less
 than $\varepsilon$.
\item $Z_{\infty,J}$ and $Z_{0,J}$ have none of the three properties.
\end{enumerate}
In the first two conditions the choice of summand may depend on
$\varepsilon$.
\end{theorem}

\begin{proof}
Let $1\le p<\infty$ and $Z=Z_{p,J}$. We first show that small sets in
the summands give small sets in the sum.
Lemma~\ref{lem:coordinate-concentration} lifts any slice $S$ in a
summand to a slice in $B_Z$ of diameter at most $\diam S+2\eta$, for
any $\eta>0$. Lifting the slices in a convex combination with their
original coefficients gives the same estimate for combinations.

For the BHP, let $U\subset B_{X_j}$ be nonempty and relatively weakly
open with small diameter. If $X_j$ is infinite-dimensional, $U$
meets $S_{X_j}$. In finite dimensions we may choose $U$ around a
sphere point with arbitrarily small diameter. Take $x\in U\cap S_{X_j}$
and $h\in S_{X_j^*}$ with $h(x)=1$. For $0<\delta<1$ the set
\[
 W=\{z\in B_Z:P_jz\in U,\ h(P_jz)>1-\delta\}
\]
is relatively weakly open and contains $\iota_jx$. As in
Lemma~\ref{lem:coordinate-concentration},
$\diam W\le\diam U+2[1-(1-\delta)^p]^{1/p}$. These three
constructions prove the sufficiency of the conditions in (1) and~(2).

Conversely, let $A\subset B_Z$ be a slice or a nonempty relatively
weakly open set. Suppose that all summands have a common positive
lower bound $d$ for diameters of sets of the given kind. Then they
are all infinite-dimensional, so we can take $u\in A\cap S_Z$. With
$T_j$ as in Lemma~\ref{lem:coordinate-product}, independent choices
in finitely many coordinates give
\begin{equation}\label{eq:sum-product-diameter}
 \diam A\ge
 \left(\sum_{j\in J}\|u_j\|^p(\diam T_j)^p\right)^{1/p}.
\end{equation}
Indeed, first approximate the coordinate diameters on any finite
subset of $J$, and then take the supremum over finite subsets.
Since $\sum_j\|u_j\|^p=1$, we get $\diam A\ge d$. This proves the
necessity in~(1).

For the necessity in~(2), let $p=1$ and suppose every convex
combination of slices of every $B_{X_j}$ has diameter at least $d>0$.
Consider $C=\sum_{i=1}^k\lambda_i S(B_Z,f_i,\alpha_i)$ with
$\|f_i\|=1$. Since $\sup_j\|f_i\circ\iota_j\|=1$, choose $j_i$
with $\|f_i\circ\iota_{j_i}\|>\max\{0,1-\alpha_i\}$. Then
\[
 T_i=\{v\in B_{X_{j_i}}: f_i(\iota_{j_i}v)>1-\alpha_i\}
\]
is a slice of $B_{X_{j_i}}$ whose image lies in $S(B_Z,f_i,\alpha_i)$.
For each coordinate $j$ so chosen, put $a_j=\sum_{i:j_i=j}\lambda_i$
and $D_j=\sum_{i:j_i=j}(\lambda_i/a_j)T_i$. Then $C$ contains
$\sum_j a_j\iota_j(D_j)$. The coordinates vary independently in
this finite sum, so its $\ell_1$-diameter is
$\sum_j a_j\diam D_j\ge d\sum_j a_j=d$.

Finally, (3) follows from Lemma~\ref{lem:infinite-sup-sums}: the BSCSP
fails, and the implications
$\mathrm{BDP}\Rightarrow\mathrm{BHP}\Rightarrow\mathrm{BSCSP}$ give
the other failures.
\end{proof}

In particular, $\ell_p(X)$ has the BDP or the BHP exactly when $X$ has the
corresponding property, for $1\le p<\infty$. The same equivalence
holds for the BSCSP when $p=1$, while $\ell_p(X)$ always has the BSCSP
when $1<p<\infty$ \cite[Proposition~7.1]{RuedaZoca2026}.

\section{Small diameter properties in Lebesgue--Bochner spaces}\label{sec:bochner}

For finite measures and $1\le p<\infty$, S.~Basu and S.~Seal proved that
the BDP and the BHP pass from $L_p(\mu,X)$ to $X$ and asked about the
converses \cite[Propositions~3.1 and~3.2, Remark~3.3]{BasuSeal2022}.
They later extended these two results to K\"othe--Bochner spaces
$E(X)$ over complete $\sigma$-finite measure spaces when simple
functions are dense, and asked whether the BSCSP of $E(X)$ implies the BSCSP of $X$
\cite[Theorem~2.6, Corollary~2.7, and the subsequent question]{BasuSeal2024}.
Theorem~\ref{thm:bochner} gives the full classification for
$1<p<\infty$. Examples~\ref{ex:bochner-bhp} and~\ref{ex:bochner-czero}
illustrate the two failures of inheritance.

Throughout this section, $(\Omega,\Sigma,\mu)$ is a measure space with
$0<\mu(\Omega)<\infty$ and $X$ is a Banach space. For $1<p<\infty$,
the elements of the Lebesgue--Bochner space $L_p(\mu,X)$ are
equivalence classes of strongly measurable functions with finite norm
$\|f\|_p=(\int_\Omega\|f(t)\|^p\,d\mu(t))^{1/p}$. An \emph{atom}
is a measurable set of positive measure whose measurable subsets are
all null or conull in that set. The results are summarized in the
following theorem, which restates Theorem~\ref{thm:B}.

\begin{theorem}[Theorem~\ref{thm:B}]\label{thm:bochner}
Let $1<p<\infty$, let $\mu$ be a finite nonzero measure, and let $X$
be a Banach space.
\begin{enumerate}
\item $L_p(\mu,X)$ has the BDP if and only if $X$ has the BDP.
\item If $\mu$ has an atom, then $L_p(\mu,X)$ has the BHP if and only if
 $X$ has the BHP. If $\mu$ is atomless, then $L_p(\mu,X)$ has the BHP if and
 only if $X$ has the BDP.
\item $L_p(\mu,X)$ has the BSCSP if and only if $X$ has the BSCSP or scalar
 $L_p(\mu)$ is infinite-dimensional.
\end{enumerate}
\end{theorem}

The proof that the BDP passes from $X$ to $L_p(\mu,X)$ uses the following consequence of uniform
convexity of scalar $L_p$. We use it again for coordinate norms in
Section~\ref{sec:semi-sums}.

\begin{lemma}\label{lem:uc-profile}
Let $1<p<\infty$, let $\nu$ be a measure, and let $f\in L_p(\nu)$
satisfy $f\ge0$ and $\|f\|_p=1$. For every $\varepsilon>0$ there is
$\delta>0$ such that $\|g-f\|_p<\varepsilon$ whenever $g\in L_p(\nu)$,
$g\ge0$, $\|g\|_p\le1$ and $\int f^{p-1}g\,d\nu>1-\delta$.
\end{lemma}
\begin{proof}
Since $\|f^{p-1}\|_q=1$ for $1/p+1/q=1$, H\"older's inequality gives
$\|(f+g)/2\|_p\ge\int f^{p-1}(f+g)/2\,d\nu>1-\delta/2$. The
assertion follows from the uniform convexity of $L_p(\nu)$.
\end{proof}

The distinction in Theorem~\ref{thm:bochner}(2) comes from the freedom to split sets of positive measure.
We record the splitting fact used below.

\begin{lemma}\label{lem:atomless-finite-splitting}
Let $1<p<\infty$ and suppose $\mu$ is atomless. Let $A$ have positive measure, let
$G\subset X$ and $\mathcal F\subset L_p(\mu,X)^*$ be finite, and let
$\theta_1,\ldots,\theta_m$ be positive numbers summing to one.
For every $\eta>0$ there is a measurable partition
$A=A_1\cup\cdots\cup A_m$ such that $\mu(A_s)=\theta_s\mu(A)$ and
\[
  \big|\Phi(y\mathbf1_{A_s})-\theta_s\Phi(y\mathbf1_A)\big|<\eta
  \qquad(y\in G,\ \Phi\in\mathcal F,\ 1\le s\le m).
\]
\end{lemma}
\begin{proof}
Let $1/p+1/q=1$. Fix $y\in G$ and $\Phi\in\mathcal F$. For a scalar
function $h\in L_p(\mu|_A)$, let $yh\mathbf1_A$ denote the function
equal to $h(t)y$ for $t\in A$ and to $0$ off $A$. Since
$\|yh\mathbf1_A\|_p=\|y\|\|h\|_p$, the map
$h\mapsto\Phi(yh\mathbf1_A)$ is a bounded linear functional on
$L_p(\mu|_A)$. As $1<p<\infty$, scalar $L_p$ duality gives a function
$g_{y,\Phi}\in L_q(\mu|_A)$ with
\[
 \Phi(yh\mathbf1_A)=\int_A h\,g_{y,\Phi}\,d\mu
 \qquad(h\in L_p(\mu|_A)).
\]
In particular, $\Phi(y\mathbf1_B)=\int_Bg_{y,\Phi}\,d\mu$ for every
measurable $B\subset A$. Since $\mu(A)<\infty$, H\"older's inequality
gives $g_{y,\Phi}\in L_1(\mu|_A)$.

Simple functions are dense in $L_1(\mu|_A)$. For each of the finitely
many pairs $(y,\Phi)\in G\times\mathcal F$, choose a simple function
$f_{y,\Phi}$ on $A$ with
\[
 \|g_{y,\Phi}-f_{y,\Phi}\|_{L_1(\mu|_A)}<\eta.
\]
Each $f_{y,\Phi}$ is constant on the cells of some finite measurable
partition of $A$. Let $A=C_1\cup\cdots\cup C_r$ be a common
refinement of these finitely many partitions. Then every
$f_{y,\Phi}$ is constant on every $C_i$.

Next we split each cell. Since $\mu$ is atomless, by
\cite[Proposition~215D]{Fremlin2001} every measurable set $C$ contains, for each
$0\le \gamma\le\mu(C)$, a measurable subset of measure $\gamma$. Fix $i$. Choose
$C_{i,1}\subset C_i$ with $\mu(C_{i,1})=\theta_1\mu(C_i)$. Having
chosen disjoint $C_{i,1},\ldots,C_{i,s-1}$ with
$\mu(C_{i,k})=\theta_k\mu(C_i)$, where $s<m$, the remaining part of
$C_i$ has measure $(\theta_s+\cdots+\theta_m)\mu(C_i)$. So we can choose
$C_{i,s}$ inside it with $\mu(C_{i,s})=\theta_s\mu(C_i)$. Finally let
$C_{i,m}$ be what remains of $C_i$. Since the $\theta_s$ sum to one,
$\mu(C_{i,m})=\theta_m\mu(C_i)$. Put
\[
 A_s=\bigcup_{i=1}^rC_{i,s}\qquad(1\le s\le m).
\]
These sets form a measurable partition of $A$, and
$\mu(A_s)=\sum_i\theta_s\mu(C_i)=\theta_s\mu(A)$.

Fix $y\in G$, $\Phi\in\mathcal F$ and $s$.
Since $f_{y,\Phi}$ is constant on each $C_i$ and
$\mu(A_s\cap C_i)=\theta_s\mu(C_i)$, we have
\[
 \int_{A_s}f_{y,\Phi}\,d\mu=\theta_s\int_A f_{y,\Phi}\,d\mu.
\]
Therefore
\[
 \big|\Phi(y\mathbf1_{A_s})-\theta_s\Phi(y\mathbf1_A)\big|
 =\Big|\int_A(\mathbf1_{A_s}-\theta_s)
 (g_{y,\Phi}-f_{y,\Phi})\,d\mu\Big|
 \le\|g_{y,\Phi}-f_{y,\Phi}\|_{L_1(\mu|_A)}<\eta.
\]
\end{proof}

\begin{proof}[Proof of Theorem~\ref{thm:bochner}]
(1) S.~Basu and S.~Seal proved that if $L_p(\mu,X)$ has the BDP for
some $1\le p<\infty$, then $X$ has the BDP
\cite[Proposition~3.2]{BasuSeal2022}. We prove the converse
for $1<p<\infty$: if $X$ has the BDP, then so does $L_p(\mu,X)$.
Normalize $\mu$ to a probability measure, which changes $L_p(\mu,X)$ only by
a scalar isometry. Given $\varepsilon>0$, choose a slice
$S=S(B_X,x^*,\alpha)$ of diameter less than $\varepsilon/4$, with
$\|x^*\|=1$, and fix $e\in S\cap S_X$. The functional
$F(z)=\int_\Omega x^*(z(t))\,d\mu(t)$ has norm one, as seen by
testing on constant functions. We claim that for some $n$ its slice
$S(B_{L_p(\mu,X)},F,1/n)$ is contained in the ball of radius $\varepsilon/2$
about the constant function $e$.

Indeed, take any sequence $f_n$ in these slices and put
$g_n(t)=\|f_n(t)\|$. Then $\|g_n\|_p\le1$ and
$\int g_n\,d\mu\ge F(f_n)\to1$, so Lemma~\ref{lem:uc-profile}
with $f=\mathbf1$ and $g=g_n$ gives $\|g_n-\mathbf1\|_p\to0$.
Put $h_n=f_n/g_n$ where $g_n>0$ and $h_n=e$ elsewhere. Now
$\|f_n-h_n\|_p=\|g_n-\mathbf1\|_p\to0$, so $F(h_n)\to1$.
On $D_n=\{t:h_n(t)\notin S\}$ we have
$1-x^*(h_n(t))\ge\alpha$. It follows that
$\alpha\mu(D_n)\le1-F(h_n)\to0$. Thus
\[
  \|h_n-e\|_p^p\le(\diam S)^p+2^p\mu(D_n),
  \qquad
  \limsup_n\|f_n-e\|_p\le\diam S<\varepsilon/4.
\]
If none of the proposed slices were contained in the stated ball,
one could choose every $f_n$ outside it, contrary to this estimate.
Choosing the resulting slice for an arbitrarily small
$\varepsilon$ proves the BDP.

(2) \emph{The case of a measure with an atom.}
On an atom $A$, a strongly measurable function is almost everywhere
constant, by approximation with simple functions. Consequently
$L_p(\mu|_A,X)$ is isometric to $X$. If $A$ is conull, $L_p(\mu,X)$ is
isometric to $X$. Otherwise
\[
 L_p(\mu,X)=L_p(\mu|_A,X)\oplus_p L_p(\mu|_{\Omega\setminus A},X).
\]
By \cite[Proposition~2.8]{BasuSeal2022}, the BHP of the first summand gives
the BHP of $L_p(\mu,X)$. The reverse implication is
\cite[Proposition~3.1]{BasuSeal2022}.

\emph{The case of an atomless measure.}
If $X$ has the BDP, part~(1) gives the BDP and hence the BHP for $L_p(\mu,X)$. Conversely,
suppose every slice of $B_X$ contains a pair at distance greater than
$\delta$, for some $\delta>0$. We show that every nonempty relatively
weakly open $U\subset B_{L_p(\mu,X)}$ contains such a pair. The set
\[
 M=\{(a+b)/2:a,b\in B_X,\ \|a-b\|>\delta\}
\]
meets every slice, since slices are convex. Hahn--Banach separation
therefore gives $\cconv M=B_X$.

Since $\mu$ is atomless, $L_p(\mu,X)$ is infinite-dimensional, so
$U$ contains a unit vector. Simple functions are dense in
$L_p(\mu,X)$, and $U$ is relatively weakly open, so after normalizing
we find a simple unit vector in $U$, written as $f=\sum_j r_jw_j\mathbf1_{A_j}$
on its support, where $r_j>0$, $w_j\in S_X$, and the $A_j$ are
disjoint sets of positive measure. We have
$\sum_j\mu(A_j)r_j^p=1$. Fix a finite family
$\mathcal F\subset S_{L_p(\mu,X)^*}$ and $\tau>0$ such that $z\in B_{L_p(\mu,X)}$ belongs
to $U$ whenever $|\Phi(z-f)|<\tau$ for all $\Phi\in\mathcal F$.
For every $j$ choose a finite convex combination
\[
 c_j=\sum_k\lambda_{jk}(a_{jk}+b_{jk})/2,\qquad
 a_{jk},b_{jk}\in B_X,\qquad \|a_{jk}-b_{jk}\|>\delta,
 \qquad \|c_j-w_j\|<\tau/2.
\]
Write $g=\sum_j r_jc_j\mathbf1_{A_j}$, so $\|g-f\|_p<\tau/2$.

Let $N$ be the total number of pairs $(j,k)$ used above. By
Lemma~\ref{lem:atomless-finite-splitting}, partition each $A_j$ into
sets $A_{jk}^+,A_{jk}^-$, both of proportion $\lambda_{jk}/2$, with
error less than $\tau/(4N)$ for every $\Phi\in\mathcal F$ and every
value $r_ja_{jk},r_jb_{jk}$ used on that cell. On these two pieces
let $u$ take the values $r_ja_{jk},r_jb_{jk}$, respectively, and
let $v$ take them in the reverse order. Set both functions equal to
zero off the support of $f$. Their pointwise norms are bounded by
$\|f(t)\|$, so $u,v\in B_{L_p(\mu,X)}$. On adding the $2N$ estimates one gets
$|\Phi(u-g)|,|\Phi(v-g)|<\tau/2$ for all $\Phi\in\mathcal F$. Thus
$u,v\in U$, while
\[
  \|u-v\|_p^p
   =\sum_{j,k}\mu(A_j)\lambda_{jk} r_j^p\|a_{jk}-b_{jk}\|^p
   >\delta^p.
\]
This proves the atomless assertion.

(3) Let $\mathcal N$ be the family of measurable sets $B\subset\Omega$
that do not coincide, modulo a null set, with a finite (possibly
empty) union of atoms. Every $B\in\mathcal N$ satisfies $\mu(B)>0$.
Note that two atoms $A$ and $A'$ either coincide or are disjoint modulo
a null set. Indeed, if $\mu(A\cap A')>0$, then $A\cap A'$ is conull in
both $A$ and $A'$.

\emph{Case $\Omega\notin\mathcal N$.} Then
$\Omega=A_1\cup\cdots\cup A_n$ modulo a null set, where
$A_1,\ldots,A_n$ are atoms and $n\ge1$ because $\mu(\Omega)>0$. By the
preceding remark, after discarding repetitions and null sets we may
assume that $A_1,\ldots,A_n$ are disjoint. By part~(2), every
$f\in L_p(\mu,X)$ equals a constant $f(A_i)\in X$ almost everywhere on
$A_i$. Since
$\|f\|_p^p=\sum_{i=1}^n\mu(A_i)\|f(A_i)\|^p$, the map
\[
 T\colon L_p(\mu,X)\to\Bigl(\bigoplus_{i=1}^nX\Bigr)_p,\qquad
 Tf=\bigl(\mu(A_i)^{1/p}f(A_i)\bigr)_{i=1}^n,
\]
is a surjective isometry. The BSCSP passes from $X$ to
$\bigl(\bigoplus_{i=1}^nX\bigr)_p$ by
\cite[Proposition~2.12]{BasuSeal2022} and induction, and back to $X$ by
Proposition~\ref{prop:finite-bscsp}. Moreover,
$\mathbf1_{A_1},\ldots,\mathbf1_{A_n}$ is a basis of $L_p(\mu)$, so
$\dim L_p(\mu)=n<\infty$.

\emph{Case $\Omega\in\mathcal N$.} We first note that every
$B\in\mathcal N$ splits as $B=P\cup R$ with $P\cap R=\varnothing$,
$\mu(P)>0$ and $R\in\mathcal N$. Indeed, $B$ is not an atom and
$\mu(B)>0$, so there is a measurable $C\subset B$ with $\mu(C)>0$ and
$\mu(B\setminus C)>0$. If $C,B\setminus C\notin\mathcal N$, then
$B\notin\mathcal N$. Hence one of $C$ and $B\setminus C$ belongs to
$\mathcal N$; call it $R$ and let $P$ be the other one.

Put $R_0=\Omega$. Applying this to $R_{k-1}$, we obtain disjoint
measurable sets $P_k$ and $R_k$ with
\[
 R_{k-1}=P_k\cup R_k,\qquad \mu(P_k)>0,\qquad R_k\in\mathcal N
 \qquad(k\ge1).
\]
Then $\Omega\setminus(P_1\cup\cdots\cup P_k)=R_k$ for every $k$. Let
$R_\infty=\bigcap_kR_k$, and put $\Omega_1=P_1\cup R_\infty$ and
$\Omega_k=P_k$ for $k\ge2$. The sets $\Omega_k$ are disjoint,
$\mu(\Omega_k)>0$, and $\Omega=\bigcup_{k\ge1}\Omega_k$. The functions
$\mathbf1_{\Omega_k}$ are nonzero with disjoint supports, hence
linearly independent, so $\dim L_p(\mu)=\infty$. Moreover,
$\|f\|_p^p=\sum_k\|f\mathbf1_{\Omega_k}\|_p^p$ for
$f\in L_p(\mu,X)$, so
\[
 L_p(\mu,X)\to\Bigl(\bigoplus_{k\ge1}L_p(\mu|_{\Omega_k},X)\Bigr)_p,
 \qquad f\mapsto(f|_{\Omega_k})_{k\ge1},
\]
is a surjective isometry onto a countably infinite $\ell_p$-sum of
nonzero spaces. Hence \cite[Proposition~7.1]{RuedaZoca2026} gives
the BSCSP for $L_p(\mu,X)$.
\end{proof}

The first example shows that the BHP can fail to pass from $X$ to
$L_p([0,1],X)$ for every $1<p<\infty$.

\begin{example}\label{ex:bochner-bhp}
Let \(H\) be \(c_0\) endowed with an equivalent norm such that \(H\) has the BHP and every slice of \(B_H\) has diameter two
\cite[Theorem~2.4]{BecerraGuerreroLopezPerezRuedaZoca2015Slices}.
For Lebesgue measure on $[0,1]$ and every $1<p<\infty$, the atomless
argument above applies to every $0<\delta<2$. Thus every nonempty
relatively weakly open subset of $B_{L_p([0,1],H)}$ has diameter two.
\end{example}

\begin{example}\label{ex:bochner-czero}
Fix $1<p<\infty$ and give $\natu$ the probability measure
$\mu(\{n\})=2^{-n}$. The map $f\mapsto(2^{-n/p}f(n))_{n\ge1}$
identifies $L_p(\mu,c_0)$ isometrically with $\ell_p(c_0)$.
Finite truncations give density of simple functions, and A.~Rueda
Zoca's result \cite[Proposition~7.1]{RuedaZoca2026} gives the BSCSP.
This yields the negative answer to the question following
\cite[Corollary~2.7]{BasuSeal2024}.
In the usual norm, $c_0$ fails the BSCSP: being a non-reflexive $M$-embedded
space, it has the strong diameter two property, that is, every finite
convex combination of slices of $B_{c_0}$ has diameter two
\cite[Theorem~4.10]{AbrahamsenLimaNygaard2013}.
\end{example}

\begin{remark}\label{rem:p-range}
The restriction $1<p<\infty$ in Theorem~\ref{thm:bochner} matters
even for scalar functions.
Although $\real$ has the BDP, both $L_1[0,1]$ and $L_\infty[0,1]$
fail the BSCSP for Lebesgue measure. Indeed, both spaces have the
Daugavet property \cite[p.~78]{Werner2001}, and the Daugavet property
implies the strong diameter two property
\cite[Theorem~4.4]{AbrahamsenLimaNygaard2013}.
\end{remark}

\section{Semi points of direct sums}\label{sec:semi-sums}

S.~Basu, P.~P.~Behera, D.~Gothwal, and S.~Seal studied semi points of
direct sums in \cite[Section~3]{BasuBeheraGothwalSeal2026}. For
$p<\infty$ their semi SCS result concerns sphere points of a two-term
$\ell_1$-sum \cite[Theorem~3.18]{BasuBeheraGothwalSeal2026}. For
$\ell_\infty$-sums their necessary coordinate condition for semi SCS
points applies to the whole ball
\cite[Theorem~3.19 and Corollary~3.21]{BasuBeheraGothwalSeal2026}.
Here we describe the semi SCS points of the whole ball for every
$1\le p<\infty$, complete the $\ell_1$ characterization of semi PC
points, and prove the converse asked in
\cite[Question~3.20]{BasuBeheraGothwalSeal2026} for two-term
$\ell_\infty$-sums.
Table~\ref{tab:semi-sums} summarizes the coordinate descriptions.

\begin{table}[ht]
\caption{Semi points of direct sums}\label{tab:semi-sums}
\centering
\begin{tabular}{@{}llll@{}}
\hline
Sum & semi denting & semi PC & semi SCS\\
\hline
$Z_{1,J}$ & one nonzero coordinate, & coordinatewise & coordinatewise\\
 & \quad semi denting \cite{BasuBeheraGothwalSeal2026} & \quad \cite{BasuBeheraGothwalSeal2026}, Thm.~\ref{thm:semipc-lp} & \quad \cite{BasuBeheraGothwalSeal2026}, Cor.~\ref{cor:semiscs-sphere}\\[2pt]
$Z_{p,J}$, $1<p<\infty$ & coordinatewise & coordinatewise & coordinatewise\\
 & \quad \cite{BasuBeheraGothwalSeal2026} & \quad \cite{BasuBeheraGothwalSeal2026}, Thm.~\ref{thm:semipc-lp} & \quad Cor.~\ref{cor:semiscs-sphere}\\[2pt]
$Z_{\infty,J}=Z_{0,J}$, $J$ finite & product & product & product\\
 & \quad \cite{BasuBeheraGothwalSeal2026}, Thm.~\ref{thm:sup-sums} & \quad \cite{BasuBeheraGothwalSeal2026}, Thm.~\ref{thm:sup-sums} & \quad Thm.~\ref{thm:sup-sums}\\[2pt]
$Z_{\infty,J}$, $Z_{0,J}$, $J$ infinite & empty & empty & empty\\
 & \quad Thm.~\ref{thm:sup-sums} & \quad Thm.~\ref{thm:sup-sums} & \quad Thm.~\ref{thm:sup-sums}\\
\hline
\end{tabular}
\end{table}
In the first two rows of Table~\ref{tab:semi-sums}, $x=(x_j)$ lies in the unit sphere, and
\emph{coordinatewise} means that $x_j/\|x_j\|$ is a point of the same
type in $B_{X_j}$ whenever $x_j\ne0$. Recall that semi denting
points, and semi PC points of infinite-dimensional balls, always have
norm one. Semi SCS points off the sphere are described in
Theorem~\ref{thm:semiscs-lp}. In the last two rows the description
holds for every point of $B_Z$. The cited results of S.~Basu,
P.~P.~Behera, D.~Gothwal, and S.~Seal are the following: semi denting
points of $\ell_1$-sums and $\ell_p$-sums
\cite[Corollary~3.5 and Theorem~3.3]{BasuBeheraGothwalSeal2026}; semi
PC points of $\ell_p$-sums for $1<p<\infty$, and the forward
implication for $p=1$
\cite[Theorems~3.12, 3.13 and Corollary~3.14]{BasuBeheraGothwalSeal2026};
semi SCS points of the sphere of two-term $\ell_1$-sums
\cite[Theorem~3.18]{BasuBeheraGothwalSeal2026}; and semi denting and
semi PC points of the sphere of two-term $\ell_\infty$-sums
\cite[Theorems~3.9 and~3.16]{BasuBeheraGothwalSeal2026}.

\subsection{\texorpdfstring{Semi SCS points of $\ell_p$-sums}{Semi SCS points of lp-sums}}\label{sec:semi-sums-scs}

A semi SCS point of an $\ell_p$-sum, for $p<\infty$, determines
a semi SCS point in every coordinate where it is nonzero. The
coefficients relating these points are constrained by the scalar
$\ell_p$ norm. On the unit sphere, the coordinate norms determine
all the coefficients.

\begin{lemma}\label{lem:semiscs-coordinates}
Let $1\le p<\infty$, let $Z=Z_{p,J}$, and suppose that
$x=(x_j)\in\semiSCS(B_Z)$. On the support
$E=\{j\in J:x_j\ne0\}$ there exist numbers $a_j>0$ such that
\[
  \sum_{j\in E}a_j^p\le1,\qquad
  x_j/a_j\in\semiSCS(B_{X_j})\quad(j\in E).
\]
\end{lemma}

\begin{proof}
For each $n\ge1$ choose a convex combination of slices
$C_n=\sum_r\lambda_r S_r\subset B(x,1/n)$.
In this paragraph the slices, weights and choices $u^r\in S_r\cap S_Z$
all correspond to this fixed $n$. Put
$a_{n,j}=\sum_r\lambda_r\|u^r_j\|$.
By Lemma~\ref{lem:coordinate-product}, each $S_r$ contains a product
$\prod_{j\in J}\|u^r_j\|T_{r,j}$ of scaled coordinate slices. Hence
\[
  \sum_r\lambda_r\|u^r_j\|T_{r,j}
       \subset P_j(C_n)\subset B(x_j,1/n).
\]
When $a_{n,j}>0$, division by $a_{n,j}$ turns the set on the left
into a convex combination of slices of $B_{X_j}$. Also,
$\sum_r\lambda_ru^r\in C_n$, so $\|x_j\|\le a_{n,j}+1/n$.
Minkowski's inequality gives $\|(a_{n,j})_{j\in J}\|_p\le1$.

Set $a_j=\liminf_n a_{n,j}$. Then $a_j\ge\|x_j\|$, and Fatou's
lemma gives $\sum_{j\in J}a_j^p\le1$. For each $j\in E$, pass to a
subsequence along which $a_{n,j}\to a_j>0$. The normalized
combinations above lie in $B(x_j/a_{n,j},1/(na_{n,j}))$.
Their centers converge to $x_j/a_j$ and their radii tend to zero.
\end{proof}

\begin{corollary}\label{cor:nonzero-semiscs}
For $1\le p<\infty$, the ball of $Z_{p,J}$ has a nonzero semi SCS
point if and only if the ball of some $X_j$ has one. Each coordinate
embedding $\iota_j$ takes semi SCS points to semi SCS points.
\end{corollary}

\begin{proof}
Given $y\in\semiSCS(B_{X_j})$ and $\varepsilon>0$, choose
$\sum_r\lambda_rT_r\subset B(y,\varepsilon/2)$.
By Lemma~\ref{lem:coordinate-concentration}, each $T_r$ lifts to
a slice $R_r$ of $B_{Z_{p,J}}$ with
$R_r\subset\iota_j(T_r)+(\varepsilon/2)B_{Z_{p,J}}$. Thus
$\sum_r\lambda_rR_r\subset B(\iota_jy,\varepsilon)$.
The converse for nonzero points follows from
Lemma~\ref{lem:semiscs-coordinates}.
\end{proof}

To prove the converse to Lemma~\ref{lem:semiscs-coordinates} for
$1<p<\infty$, we first prescribe the relative sizes of finitely
many coordinates of a slice.

\begin{lemma}\label{lem:finite-profile}
Let $1<p<\infty$, let $F\subset J$ be nonempty and finite, and fix
$a_j>0$ with $\sum_{j\in F}a_j^p=1$. Given slices $T_j$ of $B_{X_j}$
for $j\in F$ and $\varepsilon>0$, the ball of $Z=Z_{p,J}$ has a
slice contained in
\[
  \Bigl\{\sum_{j\in F}a_j\iota_jv_j:v_j\in T_j \ (j\in F)\Bigr\}
        +\varepsilon B_Z .
\]
\end{lemma}

\begin{proof}
Write $T_j=S(B_{X_j},f_j,\alpha_j)$ with $\|f_j\|=1$, and extend
$a=(a_j)_{j\in F}$ by zero on $J\setminus F$. The functional
$f(z)=\sum_{j\in F}a_j^{p-1}f_j(z_j)$ has norm one. For
$z\in S(B_Z,f,\delta)$ set $t_j=\|z_j\|$. Then
$\sum_{j\in F}a_j^{p-1}t_j\ge f(z)>1-\delta$, so by
Lemma~\ref{lem:uc-profile} for the counting measure on $J$, the
distance $\|t-a\|_p$ is uniformly small as $\delta\downarrow0$.
Moreover,
\[
  0\le \sum_{j\in F}a_j^{p-1}\bigl(t_j-f_j(z_j)\bigr)<\delta.
\]
For $\delta$ sufficiently small, $t_j>a_j/2$ and
$f_j(z_j/t_j)>1-\alpha_j$ for every $j\in F$, since $F$ is finite.
Taking $v_j=z_j/t_j$ then gives
$\|z-\sum_{j\in F}a_j\iota_jv_j\|_p=\|t-a\|_p<\varepsilon$.
\end{proof}

By Lemma~\ref{lem:semiscs-basic}, the origin is a semi SCS point of
$B_{Z_{p,J}}$ precisely when $Z_{p,J}$ has the BSCSP. The nonzero
semi SCS points are described as follows.

\begin{theorem}\label{thm:semiscs-lp}
Let $1\le p<\infty$ and $Z=Z_{p,J}$. For a nonzero
$x=(x_j)\in B_Z$ with support $E$, the following are equivalent.
\begin{enumerate}
\item $x\in\semiSCS(B_Z)$.
\item There are $a_j>0$ for $j\in E$ such that
$\sum_{j\in E}a_j^p\le1$ and $x_j/a_j\in\semiSCS(B_{X_j})$ for all
$j\in E$.
\end{enumerate}
\end{theorem}
\begin{proof}
Lemma~\ref{lem:semiscs-coordinates} gives the forward implication.
For the converse, by norm closedness of $\semiSCS(B_Z)$ and finite
truncations we may assume that $E$ is finite.
Since each $\semiSCS(B_{X_j})$, $j\in E$, is convex and contains zero,
we may increase one of the coefficients $a_j$ if necessary so that
$\sum_{j\in E}a_j^p=1$ while preserving the coordinate condition.
Write $y_j=x_j/a_j$.
For $p=1$, the assertion follows from
Corollary~\ref{cor:nonzero-semiscs} and convexity of $\semiSCS(B_Z)$,
since $x=\sum_{j\in E}a_j\iota_jy_j$.

Let $1<p<\infty$ and fix $\varepsilon>0$. For each $j\in E$, choose
a convex combination of slices
\[
  C_j=\sum_h\theta_{j,h}T_{j,h}\subset B(y_j,\varepsilon/3).
\]
For every choice $h=(h_j)_{j\in E}$, use
Lemma~\ref{lem:finite-profile} to choose a slice $R_h$ contained in
\[
  \Bigl\{\sum_{j\in E}a_j\iota_jv_j:
  v_j\in T_{j,h_j}\ (j\in E)\Bigr\}+(\varepsilon/3)B_Z.
\]
Give $R_h$ weight $\prod_{j\in E}\theta_{j,h_j}$. These weights sum
to one, and those with $h_j=k$ sum to $\theta_{j,k}$.
By convexity of $T_{j,k}$, the resulting convex combination of
slices is contained in
\[
  \Bigl\{\sum_{j\in E}a_j\iota_jv_j:
  v_j\in C_j\ (j\in E)\Bigr\}+(\varepsilon/3)B_Z
  \subset B(x,\varepsilon),
\]
since $\sum_{j\in E}a_j^p=1$. This proves the converse.
\end{proof}

Suppose $Z_{p,J}$ has the BSCSP. For $p=1$ we obtain
\begin{equation}\label{eq:semiscs-l1}
  \semiSCS(B_{Z_{1,J}})
  =\cconv\Bigl(\{0\}\cup
     \bigcup_{j\in J}\iota_j\bigl(\semiSCS(B_{X_j})\bigr)\Bigr).
\end{equation}
Indeed, every finite truncation in the theorem is such a convex
combination, and the left-hand side is closed and convex. For
$1<p<\infty$, the semi SCS set is the norm closure of the origin
together with all finite sums $\sum_{j\in F}a_j\iota_jy_j$ where
$a_j>0$, $\sum_{j\in F}a_j^p\le1$ and $y_j\in\semiSCS(B_{X_j})$.
This follows by taking finite truncations in
Theorem~\ref{thm:semiscs-lp}. The BSCSP assumption holds for every
countably infinite sum in this latter range, by
\cite[Proposition~7.1]{RuedaZoca2026}. When the BSCSP fails, the semi SCS set
is empty.

\begin{corollary}\label{cor:semiscs-sphere}
Let $1\le p<\infty$ and $x=(x_j)\in S_{Z_{p,J}}$. Then
\[
   x\in\semiSCS(B_{Z_{p,J}})
   \quad\Longleftrightarrow\quad
   x_j/\|x_j\|\in\semiSCS(B_{X_j})\quad\text{for every }x_j\ne0 .
\]
\end{corollary}

\begin{proof}
For a semi SCS point, Theorem~\ref{thm:semiscs-lp} supplies
$a_j\ge\|x_j\|$ on its support. Since $\sum_j\|x_j\|^p=1$, equality
must hold in every such coordinate. Conversely, the normalized
coordinates satisfy the theorem with $a_j=\|x_j\|$.
\end{proof}

For $p=1$ and two summands, Corollary~\ref{cor:semiscs-sphere} is
\cite[Theorem~3.18]{BasuBeheraGothwalSeal2026}. For $1<p<\infty$ it
is the semi SCS counterpart of the descriptions of semi denting and
semi PC points in \cite[Theorems~3.3 and~3.13]{BasuBeheraGothwalSeal2026}.
Note that for $p=1$ a semi SCS point of the sphere can have more
than one nonzero coordinate, whereas a semi denting point has only
one nonzero coordinate \cite[Corollary~3.5]{BasuBeheraGothwalSeal2026}.

\subsection{\texorpdfstring{Semi PC points of $\ell_p$-sums}{Semi PC points of lp-sums}}

For $1<p<\infty$ the next theorem is
\cite[Theorems~3.12 and~3.13]{BasuBeheraGothwalSeal2026}. For $p=1$,
\cite[Corollary~3.14]{BasuBeheraGothwalSeal2026} gives the forward
implication, with the proof only indicated. The converse for $p=1$ is
new. Our proof treats all $1\le p<\infty$ at once. 

\begin{theorem}\label{thm:semipc-lp}
Let $1\le p<\infty$, let $Z=Z_{p,J}$, and let $x=(x_j)\in S_Z$. Then
\[
 x\in\semiPC(B_Z)
 \quad\Longleftrightarrow\quad
 x_j/\|x_j\|\in\semiPC(B_{X_j})\quad\text{for every }x_j\ne0 .
\]
\end{theorem}
\begin{proof}
Suppose first that $x\in\semiPC(B_Z)$. Fix $j\in J$ with
$x_j\ne0$ and $0<\varepsilon<\|x_j\|$. Choose a nonempty
relatively weakly open set $A\subset B_Z\cap B(x,\varepsilon)$
and $u=(u_j)\in A$. By Lemma~\ref{lem:coordinate-product}, there is
a nonempty relatively weakly open set $T_j\subset B_{X_j}$
such that $\|u_j\|T_j\subset P_j(A)$. For every $v\in T_j$,
\[
  \left\|v-\frac{x_j}{\|x_j\|}\right\|
  \le\frac{\|\|u_j\|v-x_j\|+
  |\|u_j\|-\|x_j\||}{\|x_j\|}
  <\frac{2\varepsilon}{\|x_j\|}.
\]
Hence $x_j/\|x_j\|\in\semiPC(B_{X_j})$.

Conversely, suppose that $x_j/\|x_j\|\in\semiPC(B_{X_j})$
whenever $x_j\ne0$. By norm closedness of $\semiPC(B_Z)$
and approximation by normalized finite truncations, we may
assume that $E=\{j\in J:x_j\ne0\}$ is finite.

Given $\varepsilon>0$, for each $j\in E$ choose a nonempty
relatively weakly open set
$
  U_j\subset B_{X_j}\cap
  B\left(\frac{x_j}{\|x_j\|},\frac{\varepsilon}{2}\right)
$
and $u_j\in U_j\cap S_{X_j}$. If $X_j$ is infinite-dimensional, such
$u_j$ exists by Remark~\ref{rem:sphere}. If $X_j$ is
finite-dimensional, take $u_j=x_j/\|x_j\|$ and
$U_j=B_{X_j}\cap B(u_j,\varepsilon/2)$, which is relatively weakly
open because the weak and norm topologies of $X_j$ coincide.
Put $w=\sum_{j\in E}\|x_j\|\iota_j u_j$.

As $z\to w$ weakly in $B_Z$, weak lower semicontinuity
of the norm gives
\[
  \liminf_{z\to w}\|z_j\|\ge\|w_j\|=\|x_j\|
\qquad(j\in E).
\]
Since
\[
  \sum_{j\in J}\|z_j\|^p\le\sum_{j\in E}\|x_j\|^p,
\]
it follows that $\|z_j\|\to\|x_j\|$ for $j\in E$ and
$\sum_{j\notin E}\|z_j\|^p\to0$.
Moreover, $z_j/\|z_j\|\to u_j$ weakly for $j\in E$,
so eventually $z_j/\|z_j\|\in U_j$. Hence
\[
  \|z_j-x_j\|\le|\|z_j\|-\|x_j\||
      +\|x_j\|\varepsilon/2
  \qquad(j\in E).
\]
Since $E$ is finite, it follows that
$\limsup_{z\to w}\|z-x\|\le\varepsilon/2$.
Thus $w$ has a relatively weakly open neighborhood
in $B_Z$ contained in $B(x,\varepsilon)$.
\end{proof}

On the unit sphere of an $\ell_p$-sum with $1\le p<\infty$, semi PC
and semi SCS points are therefore described by analogous coordinatewise
conditions (compare Corollary~\ref{cor:semiscs-sphere}).
Semi denting
points behave differently when $p=1$. Such a point has exactly one
nonzero coordinate \cite[Theorem~3.4 and
Corollary~3.5]{BasuBeheraGothwalSeal2026}.

\subsection{\texorpdfstring{$\ell_\infty$-sums and $c_0$-sums}{l-infinity-sums and c0-sums}}

The next theorem gives a product formula for finite $\ell_\infty$-sums
and determines the three semi point sets for infinite $\ell_\infty$-sums
and $c_0$-sums.

\begin{theorem}\label{thm:sup-sums}
Let $Z$ be $Z_{\infty,J}$ or $Z_{0,J}$.
\begin{enumerate}
\item If $J$ is finite, then
\begin{gather*}
 \semiDent(B_Z)=\prod_{j\in J}\semiDent(B_{X_j}),\qquad
 \semiPC(B_Z)=\prod_{j\in J}\semiPC(B_{X_j}),\\
 \semiSCS(B_Z)=\prod_{j\in J}\semiSCS(B_{X_j}).
\end{gather*}
\item If $J$ is infinite, then every convex combination of slices of
$B_Z$ has diameter two. In particular,
\[
 \semiDent(B_Z)=\semiPC(B_Z)=\semiSCS(B_Z)=\varnothing .
\]
\end{enumerate}
\end{theorem}

\begin{proof}
(1) Since $Z_{\infty,J}=X_{j_0}\oplus_\infty Z_{\infty,J\setminus\{j_0\}}$
isometrically for every $j_0\in J$, induction reduces the assertion to
two summands. Let $Z=X\oplus_\infty Y$, and fix $(x,y)\in B_Z$ and
$\varepsilon>0$.
For
semi denting and semi PC points on the unit sphere this case is
\cite[Theorems~3.9 and~3.16]{BasuBeheraGothwalSeal2026}; the
following argument treats all three kinds at once on the whole ball.
In the supremum
norm, $B((x,y),\varepsilon)=B(x,\varepsilon)\times B(y,\varepsilon)$.
Hence, by Lemma~\ref{lem:infty-products}, $B_Z$ has a set of a given
kind inside $B((x,y),\varepsilon)$ if and only if $B_X$ and $B_Y$
have sets of that kind inside $B(x,\varepsilon)$ and
$B(y,\varepsilon)$, respectively.

(2) The first assertion is Lemma~\ref{lem:infinite-sup-sums}. A
semi SCS point would give convex combinations of slices of
arbitrarily small diameter, so $\semiSCS(B_Z)=\varnothing$. The
inclusions $\semiDent(B_Z)\subset\semiPC(B_Z)\subset\semiSCS(B_Z)$
finish the proof.
\end{proof}

The semi SCS case of part~(1) answers
\cite[Question~3.20]{BasuBeheraGothwalSeal2026} affirmatively.
Part~(2) gives empty semi point sets for every infinite family of
nonzero summands. In particular, the coordinate conditions of
\cite[Corollaries~3.10, 3.17, and~3.21]{BasuBeheraGothwalSeal2026}
are insufficient for infinite families, as already observed in
\cite[Remark~3.22]{BasuBeheraGothwalSeal2026}. For instance, for
scalar summands every coordinate of $(1,1,\ldots)\in B_{\ell_\infty}$
is a denting point of $[-1,1]$, yet the sequence belongs to none of the
three semi point sets.

\section{Semi points in projective tensor products}\label{sec:tensors}

The projective tensor product of $X$ and $Y$, denoted by $X\pten Y$,
is the completion of the algebraic tensor product $X\otimes Y$
endowed with the norm
\[
 \|z\|_{\pi}=\inf\Bigl\{\sum_{n=1}^k\|x_n\|\|y_n\|:
 z=\sum_{n=1}^k x_n\otimes y_n\Bigr\},
\]
where the infimum is taken over all such representations of $z$.
Recall that $A\otimes D=\{a\otimes b:a\in A,\ b\in D\}$ for subsets
$A\subset X$ and $D\subset Y$. It is well known that
$\|x\otimes y\|_{\pi}=\|x\|\|y\|$ for every $x\in X$ and $y\in Y$, and
that the closed unit ball of $X\pten Y$ is the closed convex hull of
$S_X\otimes S_Y$. In particular, every slice of $B_{X\pten Y}$ meets
$S_X\otimes S_Y$. We identify $(X\pten Y)^*$ with the space of bounded
bilinear forms on $X\times Y$. For more background on tensor products
and the identifications above, we refer the reader to \cite{Ryan2002}.

S.~Basu, P.~P.~Behera, D.~Gothwal, and S.~Seal proved that the tensor product of two
semi denting points is semi denting
\cite[Corollary~5.2]{BasuBeheraGothwalSeal2026}.
The following theorem proves the converse and shows that every
semi denting tensor is elementary. The other converse in
\cite[Question~5.3]{BasuBeheraGothwalSeal2026}, concerning semi SCS
tensors, fails by Example~\ref{ex:mixed-converse}.

\begin{theorem}[Theorem~\ref{thm:C}]\label{thm:semident-tensors}
Let $X$ and $Y$ be Banach spaces. Then
\[
 \semiDent(B_{X\pten Y})
 =\semiDent(B_X)\otimes\semiDent(B_Y).
\]
\end{theorem}

\begin{proof}
First let $u\in\semiDent(B_{X\pten Y})$. For each $n\in\natu$, choose a
slice $T_n\subset B_{X\pten Y}\cap B(u,1/n)$ and a point
$
u_n=x_n\otimes y_n\in T_n\cap(S_X\otimes S_Y)$.
Then $u_n\to u$ in projective norm, and $\|u\|_\pi=1$.
We first show that $u$ is elementary.
Choose $N$ such that $\|u-u_N\|_\pi<1/2$, and choose
$f\in S_{X^*}$ and $g\in S_{Y^*}$ with $f(x_N)=g(y_N)=1$.
Thus $c=(f\otimes g)(u)>1/2$.
The contractions
\[
P=I_X\otimes g:X\pten Y\longrightarrow X,
\qquad Q=f\otimes I_Y:X\pten Y\longrightarrow Y
\]
satisfy
\[
 P(u_n)\otimes Q(u_n)=(f\otimes g)(u_n)u_n.
\]
By continuity, $P(u)\otimes Q(u)=cu$. Since $c\ne0$, the tensor
$u$ is elementary. As its norm is one, we can write
$u=a\otimes b$ with $a\in S_X$ and $b\in S_Y$.

Fix $0<\eta<1$. Choose a slice
\[
 T=S(B_{X\pten Y},\Psi,\alpha)\subset B(a\otimes b,\eta),
 \qquad \|\Psi\|=1,
\]
and, by shrinking it if necessary, assume that $0<\alpha<1$.
Choose $x_0\in S_X$ and $y_0\in S_Y$ such that
$\Psi(x_0,y_0)>1-\alpha$. Then
\[
 R=\{x\in B_X:\Psi(x,y_0)>1-\alpha\}
\]
is a nonempty slice of $B_X$: indeed,
$\|\Psi(\,\cdot\,,y_0)\|>1-\alpha>0$.
Choose $b^*\in S_{Y^*}$ with $b^*(b)=1$, and put $t=b^*(y_0)$.
For every $x\in R$, we have $x\otimes y_0\in T$, so applying the
contraction $I_X\otimes b^*$ gives
\[
 \|tx-a\|\le\|x\otimes y_0-a\otimes b\|_\pi<\eta.
\]
It follows that $1-\eta<|t|\le1$. Let
$\sigma=\sign(t)$. For every $x\in R$,
\[
 \|\sigma x-a\|
 \le\|tx-a\|+(1-|t|)\|x\|<2\eta.
\]
Since $\sigma R$ is a slice, $a\in\semiDent(B_X)$.
Interchanging the factors yields $b\in\semiDent(B_Y)$.

For the reverse inclusion, let $a\in\semiDent(B_X)$ and
$b\in\semiDent(B_Y)$. Then $a\otimes b\in\semiDent(B_{X\pten Y})$ by \cite[Corollary~5.2]{BasuBeheraGothwalSeal2026}. 
\end{proof}

For semi SCS points, an elementary tensor still imposes a necessary
condition on both of its factors.

\begin{proposition}\label{prop:semiscs-factors}
Let $a\in S_X$ and $b\in S_Y$. If
$a\otimes b\in\semiSCS(B_{X\pten Y})$, then
$a\in\semiSCS(B_X)$ and $b\in\semiSCS(B_Y)$.
\end{proposition}

\begin{proof}
Fix $0<\eta<1$, and choose a convex combination of slices
\[
 \sum_{i=1}^n\lambda_i T_i\subset B(a\otimes b,\eta),
\qquad T_i=S(B_{X\pten Y},\Psi_i,\alpha_i),\quad \|\Psi_i\|=1.
\]
Shrinking the slices, we may assume
that $0<\alpha_i<1$.
Choose $b^*\in S_{Y^*}$ with $b^*(b)=1$.
For each $i$, choose $u_i\in S_X$ and $v_i\in S_Y$ with
$u_i\otimes v_i\in T_i$. Changing both signs if necessary,
we may arrange that $t_i=b^*(v_i)\ge0$.
The set
\[
 R_i=\{x\in B_X:\Psi_i(x,v_i)>1-\alpha_i\}
\]
is a nonempty slice of $B_X$, since
$\|\Psi_i(\,\cdot\,,v_i)\|\ge \Psi_i(u_i,v_i)>1-\alpha_i>0$.
For every choice of $x_i\in R_i$, applying $I_X\otimes b^*$ to
$\sum_i\lambda_i x_i\otimes v_i\in\sum_i\lambda_iT_i$ gives
\begin{equation}\label{eq:tensor-contraction}
 \left\|\sum_{i=1}^n\lambda_i t_i x_i-a\right\|<\eta.
\end{equation}
Since $0\le t_i\le1$ and $\|a\|=1$, we have
\[
  1-\eta<\left\|\sum_{i=1}^n\lambda_i t_i x_i\right\|
  \le\sum_{i=1}^n\lambda_i t_i\le1.
\]
Hence
\[
  \left\|\sum_{i=1}^n\lambda_i x_i-a\right\|
  \le\left\|\sum_{i=1}^n\lambda_i t_i x_i-a\right\|
      +\sum_{i=1}^n\lambda_i(1-t_i)\|x_i\|
  <\eta+1-\sum_{i=1}^n\lambda_i t_i<2\eta.
\]
Thus $\sum_{i=1}^n\lambda_i R_i\subset B(a,2\eta)$, so
$a\in\semiSCS(B_X)$. The same argument with the factors interchanged
proves the assertion for $b$.
\end{proof}

The mixed result in \cite[Theorem~5.1]{BasuBeheraGothwalSeal2026}
asserts that a semi denting point tensored with a semi SCS point is
semi SCS. Its converse, also asked in
\cite[Question~5.3]{BasuBeheraGothwalSeal2026}, fails even in finite
dimensions: the factors in Proposition~\ref{prop:semiscs-factors}
need not be semi denting.

\begin{example}\label{ex:mixed-converse}
Let $X=Y=\ell_1^2$ and $a=b=(1/2,1/2)$.
Then $a\otimes b$ is an SCS point of $B_{X\pten Y}$, whereas
neither $a$ nor $b$ is semi denting.
\end{example}

\begin{proof}
Every slice of $B_{\ell_1^2}$ contains a vertex at which its defining
functional attains its maximum. Each vertex $\pm e_1,\pm e_2$ is
at distance at least $1$ from $a$. Thus no slice is contained in
$B(a,1)$, and $a$ and $b$ are not semi denting.
Under the canonical isometry $\ell_1^2\pten\ell_1^2=\ell_1^4$,
the tensor $a\otimes b$ corresponds to $z=(1/4,1/4,1/4,1/4)$.
For $0<\delta<1$, the slices
\[
 R_k=\{w\in B_{\ell_1^4}:w_k>1-\delta\},\qquad 1\le k\le4,
\]
contain $e_k$ and satisfy $\|w-e_k\|_1<2\delta$ for every
$w\in R_k$. Therefore
\[
 z\in\tfrac14(R_1+R_2+R_3+R_4)\subset B(z,2\delta),
\]
which proves the assertion.
\end{proof}

We next show that the elementary-tensor description in
Theorem~\ref{thm:semident-tensors} has no counterpart for semi PC
or semi SCS points. For every infinite index set $I$,
\begin{equation}\label{eq:ell1-points}
  \PC(B_{\ell_1(I)})=\semiPC(B_{\ell_1(I)})=S_{\ell_1(I)}\quad\text{and}\quad
\semiSCS(B_{\ell_1(I)})=B_{\ell_1(I)}.
\end{equation}
Indeed, let $x\in S_{\ell_1(I)}$ and $\varepsilon>0$. Choose a finite
nonempty set $F\subset I$ with $\sum_{i\notin F}|x_i|<\varepsilon$, and let $W$
be the set of $w\in B_{\ell_1(I)}$ with $|w_i-x_i|<\varepsilon/|F|$
for $i\in F$. Then $W$ is relatively weakly open and contains $x$.
Every $w\in W$ satisfies $\sum_{i\in F}|w_i|>1-2\varepsilon$, hence
$\sum_{i\notin F}|w_i|<2\varepsilon$ and $\|w-x\|_1<4\varepsilon$.
Thus $x\in\PC(B_{\ell_1(I)})$, while semi PC points of an
infinite-dimensional ball have norm one. Finally, the slices
$\{w\in B_{\ell_1(I)}:\pm w_i>1-\delta\}$ lie in $B(\pm e_i,2\delta)$, so the points
$\pm e_i$ are semi denting. As $\semiSCS(B_{\ell_1(I)})$ is convex
(Lemma~\ref{lem:semiscs-basic}) and norm closed, it contains
$\cconv\{\pm e_i:i\in I\}=B_{\ell_1(I)}$.

\begin{example}\label{ex:tensor-points}
Let $X=Y=\ell_1$ and identify $X\pten Y$ with
$\ell_1(\natu\times\natu)$. The unit vector
\[
 u=\tfrac12(e_1\otimes e_1+e_2\otimes e_2)
\]
is both a PC point and an SCS point of $B_{X\pten Y}$, but is not
an elementary tensor. Consequently, neither of the identities
\[
 \semiPC(B_{X\pten Y})=\semiPC(B_X)\otimes\semiPC(B_Y)
\]
and
\[
 \semiSCS(B_{X\pten Y})=\semiSCS(B_X)\otimes\semiSCS(B_Y)
\]
holds in general, even when both factors are infinite-dimensional.
\end{example}

\begin{proof}
As a matrix indexed by $\natu\times\natu$, $u$ has rank two, so it is
not an elementary tensor. Since $\|u\|_1=1$, the identity
\eqref{eq:ell1-points} shows that $u$ is a PC point.
For $0<\delta<1$, let
$R_{kk}=\{w\in B_{X\pten Y}:w_{kk}>1-\delta\}$, $k=1,2$.
These slices contain $e_k\otimes e_k$ and satisfy
$\|w-e_k\otimes e_k\|_1<2\delta$ for $w\in R_{kk}$.
Hence
\[
 u\in\tfrac12(R_{11}+R_{22})\subset B(u,2\delta),
\]
so $u$ is an SCS point as well.
\end{proof}

\section*{Declaration on the use of generative AI}
The authors used Anthropic's Claude to create tables, check the proofs and references, and to revise the exposition. The authors take full responsibility for the content.

\end{document}